\documentclass[11pt]{amsart}
\usepackage[T1]{fontenc}
\usepackage[utf8]{inputenc}
\usepackage{lmodern}
\usepackage{amsmath,amssymb,amsthm,mathtools}
\usepackage{tikz}
\usetikzlibrary{arrows}
\usepackage[a4paper,margin=30mm]{geometry}
\usepackage[hidelinks]{hyperref}
\usepackage{dashrule}
\hypersetup{pdftitle={On the vanishing of some mod p multiplicity spaces for supersingular representations of GL2 over a p-adic field},pdfauthor={Haoran Wang and Yuting Yang}}
\newtheorem{theorem}{Theorem}[section]
\newtheorem{corollary}[theorem]{Corollary}
\newtheorem{proposition}[theorem]{Proposition}
\newtheorem{lemma}[theorem]{Lemma}
\theoremstyle{definition}
\newtheorem{definition}[theorem]{Definition}
\theoremstyle{remark}

\DeclareMathOperator{\GL}{GL}
\DeclareMathOperator{\Hom}{Hom}

\DeclareMathOperator{\End}{End}
\DeclareMathOperator{\ind}{ind}

\DeclareMathOperator{\Sym}{Sym}

\DeclareMathOperator{\Res}{Res}
\DeclareMathOperator{\Span}{span}

\theoremstyle{plain} % 确保标题黑体，正文斜体
\newtheorem*{thm*}{Theorem} % 带星号表示无序号

\definecolor{mypurple}{RGB}{150, 0, 200} % 定义一种紫色

\numberwithin{equation}{section}
\allowdisplaybreaks[1]
\title[]{On the vanishing of some mod $p$ multiplicity spaces for supersingular representations of ${\rm GL}_2$ over a $p$-adic field}

\author{Haoran Wang}
\address{Academy for Multidisciplinary Studies, Capital Normal University, Beijing 100048}
\email{haoran@cnu.edu.cn}
\author{Yuting Yang}
\address{School of Mathematical Sciences, Capital Normal University, Beijing 100048}
\email{yangyuting0223@163.com}

\date{}
\begin{document}

\begin{abstract}
% Revised abstract: editable working copy.
Let $p$ be any prime and $F$ a finite extension of $\mathbb{Q}_p$.
We prove that
\[
  \Hom_H(\pi|_H,\eta)=0
\]
for every irreducible smooth supersingular $\overline{\mathbb{F}}_p$-representation
$\pi$ of $\GL_2(F)$ with a central character and every smooth
character $\eta$ of $H$, where $H$ is either the diagonal torus or
the multiplicative group of an unramified quadratic extension of $F$.
Together with the ramified case established in our
companion paper, this yields the same vanishing for every maximal torus.
\end{abstract}

\maketitle

\section{Introduction}
% Revised introduction: editable working copy.

Let $p$ be a prime and $F$ a finite extension of $\mathbb{Q}_p$.
Set $G=\GL_2(F)$ and $\mathbb{F}=\overline{\mathbb{F}}_p$.
For a smooth $\mathbb{F}$-representation $\pi$ of $G$, a maximal torus $H$ of $G$,
and a smooth character $\eta:H\to\mathbb{F}^\times$, understanding the multiplicity space
\begin{equation} \label{eqn::multiplicity_intro}
  \Hom_H(\pi|_H,\eta)
\end{equation}
is a basic problem in mod $p$ branching theory. These Hom-spaces form
the degree-zero part of homological branching laws.

For $F=\mathbb{Q}_p$ and $p>2$, Morra established the vanishing of
\eqref{eqn::multiplicity_intro} for nonsplit tori $H$ \cite{morra}. More precisely, if $L/\mathbb{Q}_p$ is quadratic
and $\pi$ is an admissible $\mathbb{F}$-representation of finite length whose
Jordan--H\"older factors are all infinite-dimensional and absolutely
irreducible, then
\[
  \Hom_{L^\times}(\pi|_{L^\times},\eta)=0
\]
for every smooth character $\eta$ of $L^\times$
\cite[Corollary~1.6]{morra}. His work also describes restrictions to
$\mathcal{O}_L^\times$ and higher extension groups. These results raise the
question of whether the degree-zero vanishing persists over more
general finite extensions of $\mathbb{Q}_p$.

Chen and Wang \cite{chen-wang} establish homological branching laws for
principal series and special representations over general $F$.
Their treatment of supersingular representations is restricted to
$F=\mathbb{Q}_p$. In the supersingular case, their results imply the
vanishing of \eqref{eqn::multiplicity_intro} for every smooth character
$\eta$ of $H$, under the assumption $p\geq 5$.

In this paper, we establish the degree-zero vanishing for supersingular
representations over arbitrary finite extensions $F/\mathbb{Q}_p$, including
$p=2$. Let $L/F$ be an unramified quadratic extension, embedded in
$M_2(F)$ as in Section~3, and let $T$ be the diagonal torus of $G$. Our main result is the following theorem. 

\begin{theorem}\label{thm:main}
Let $\pi$ be an irreducible smooth supersingular representation of $G$
over $\mathbb{F}$ with a central character. If $H\in\{L^\times,T\}$, then
\[
  \Hom_H(\pi|_H,\eta)=0
\]
for every smooth character $\eta:H\to\mathbb{F}^\times$.
\end{theorem}

The corresponding vanishing for ramified quadratic extensions was
established in our companion paper \cite[Corollary~2.9]{liu-wang-yang}, motivated by its application to invariant multilinear forms. Since every maximal $F$-torus of $\GL_2$ is, up to conjugacy,
either split or associated with a quadratic extension of $F$, we
obtain the following consequence.

\begin{corollary}\label{thm:all tori}
Let $\pi$ be an irreducible smooth supersingular representation of $G$
over $\mathbb{F}$ with a central character, and let $H$ be the group of
$F$-points of a maximal $F$-torus of $\GL_2$. Then
\[
  \Hom_H(\pi|_H,\eta)=0
\]
for every smooth character $\eta:H\to\mathbb{F}^\times$.
\end{corollary}

The supersingular argument of \cite{chen-wang} relies on finite
presentation. For $F\neq\mathbb{Q}_p$, irreducible supersingular
representations with a central character are not finitely presented
\cite{Schraen,wu}, so that argument does not extend directly;
see also \cite[Remark~1.2(i)]{chen-wang}. We work directly with universal
supersingular quotients. Equivariant linear forms on these quotients
are identified with the kernel of the map induced by precomposition
with the Hecke operator. We prove that this map is injective using
Mackey decomposition and unipotent coinvariants.

Let $\mathcal{O}_F$ and $\mathcal{O}_L$ denote the rings of integers of
$F$ and $L$, respectively. Set $K=\GL_2(\mathcal{O}_F)$ and $Z=Z(G)$,
and fix a uniformizer $\varpi_F$ of $F$.
Let $\sigma=\sigma_{\vec{r}}$ be the representation of $KZ$ defined in
Definition~\ref{Def: Serre weight}, and write $\ind_{KZ}^{G}\sigma$
for its compact induction to $G$. Let $\Phi$ be the Hecke operator
normalized as in Proposition~\ref{prop:Hecke operator}. Then
\[
  \End_G(\ind_{KZ}^{G}\sigma)=\mathbb{F}[\Phi].
\]
The universal supersingular quotient is the smooth representation $\ind_{KZ}^{G}\sigma / \Phi (\ind_{KZ}^{G}\sigma)$.
We use the subgroup
\[
  H_0=
  \begin{cases}
    L^\times=\mathcal{O}_L^\times Z, & \text{if }H=L^\times,\\
    T_0=T(\mathcal{O}_F)Z, & \text{if }H=T.
  \end{cases}
\]
In either case, $H_0$ is compact modulo $Z$.

\begin{theorem}\label{thm:universal}
For every weight $\sigma=\sigma_{\vec{r}}$ as above and every
smooth character $\eta:H_0\to\mathbb{F}^\times$, we have
\[
  \Hom_{H_0}\bigl((\ind_{KZ}^{G}\sigma / \Phi (\ind_{KZ}^{G}\sigma))|_{H_0},\eta\bigr)=0.
\]
\end{theorem}

Theorem~\ref{thm:universal} combines Theorems~\ref{thm:unram main thm} and~\ref{thm:T main thm}. Its proof
begins with the natural identification
\[
  \Hom_{H_0}\bigl((\ind_{KZ}^{G}\sigma /\Phi( \ind_{KZ}^{G}\sigma) )|_{H_0},\eta\bigr)
  \cong \ker(\Phi^*),
\]
where
\[
  \begin{aligned}
    \Phi^*:\Hom_{H_0}( (\ind_{KZ}^{G}\sigma) |_{H_0},\eta)
      &\longrightarrow \Hom_{H_0}( (\ind_{KZ}^{G}\sigma) |_{H_0},\eta),\\
    \ell&\longmapsto \ell\circ\Phi.
  \end{aligned}
\]
We therefore seek to prove that $\Phi^*$ is injective.

We use the Mackey decomposition of $ (\ind_{KZ}^{G}\sigma) |_{H_0}$ to describe
equivariant linear forms by families of functionals on individual
summands. Frobenius reciprocity and unipotent coinvariants determine
these local spaces. Extending the calculations of
\cite[Sections~3.2.2 and~4.2.1]{chen-wang}, we then obtain explicit formulas
for precomposition by $\Phi$. The resulting relations force every
element of $\ker(\Phi^*)$ to vanish. This calculation applies uniformly
to all finite extensions $F/\mathbb{Q}_p$ and all primes $p$.

To deduce Theorem~\ref{thm:main}, recall that a representation $\pi$
as in that theorem admits a $G$-equivariant surjection \cite{B-L}
\[
  (\ind_{KZ}^{G}\sigma /\Phi( \ind_{KZ}^{G}\sigma)) \otimes(\chi\circ\det)
    \twoheadrightarrow \pi
\]
for some $\sigma=\sigma_{\vec{r}}$ and some smooth character
$\chi:F^\times\to\mathbb{F}^\times$. Precomposition with this quotient
map gives an injection on spaces of $H_0$-equivariant linear forms.
Moving the twist to the target replaces $\eta|_{H_0}$ by the smooth character
\[
  \eta|_{H_0}\cdot\bigl((\chi\circ\det)|_{H_0}\bigr)^{-1}.
\]
Theorem~\ref{thm:universal} applies to this character and gives
\[
  \Hom_{H_0}(\pi|_{H_0},\eta|_{H_0})=0,
\]
which implies the required vanishing over $H$.

Section~2 recalls the Serre weights, compact induction, and the
normalization of $\Phi$. Section~3 proves Theorem~\ref{thm:universal}
for the unramified nonsplit torus. Section~4 treats $T_0$ and
completes the split case.

\subsection*{The AI disclosure}

The authors proved the main results for $p\geq 3$ by hand, and extended the results to $p=2$ with the assistance of ChatGPT.
They used ChatGPT to help with language editing and proofreading.

\subsection*{Acknowledgements}

This work is supported by the National Key R\&D Program of China 2023YFA1009702, the National Natural Science Foundation of China (Grant No. 12371011), and the Beijing Natural Science Foundation (Grant No. 1262003).

\section{Preliminaries}

Fix a uniformizer $\varpi_F$ of $F$, and let $v_F$ be the valuation on $F$ such that $v_F(\varpi_F)=1$. Let $k_F$ be the residue field of $F$ and fix an embedding $k_F\hookrightarrow\mathbb{F}$. Define $q=|k_F|=p^f$. For $a\in\mathcal{O}_F$, let $\bar{a}\in k_F$ denote its reduction modulo $\varpi_F$. For $\lambda\in k_F$, we denote by $[\lambda]\in \mathcal{O}_F$ its Teichmüller lift, which satisfies $\overline{[\lambda]} = \lambda$ and $[\lambda]^q=[\lambda]$.

\begin{definition}\label{Def: Serre weight}
    For $\vec{r}=(r_1,\ldots,r_f)\in\{0,1,\ldots,p-1\}^f$, let $(\sigma_{\vec{r}}, V_{\sigma_{\vec{r}}})$ be the irreducible smooth representation of $KZ$ over $\mathbb{F}$ whose underlying space $V_{\sigma_{\vec{r}}}:=\Sym^{\vec{r}}(\mathbb{F}^2)$ is the $\mathbb{F}$-vector subspace of $\bigotimes_{i=1}^f \mathbb{F}[x_i,y_i]$ consisting of multi-homogeneous polynomials of degree $r_i$ in $(x_i, y_i)$ for each $1\le i\le f$. The action of $KZ$ on $V_{\sigma_{\vec{r}}}$ is defined by letting $\varpi_F\in Z$ act trivially and letting $\begin{psmallmatrix} a&b\\c&d \end{psmallmatrix}\in K$ act on $g_1(x_1,y_1)\otimes \cdots \otimes g_f(x_f,y_f)\in V_{\sigma_{\vec{r}}}$ via
    \[
        \begin{pmatrix} a&b\\c&d \end{pmatrix}\cdot(g_1\otimes \cdots \otimes g_f)
        =\bigotimes_{i=1}^f g_i\left(\bar{a}^{p^{i-1}}x_i+\bar{c}^{p^{i-1}}y_i,\bar{b}^{p^{i-1}}x_i+\bar{d}^{p^{i-1}}y_i\right).
    \]
    
    For $\vec{j}=(j_1,\ldots,j_f)$ with $0\le j_i\le r_i$ for all $1\le i\le f$, put $e_{i,j_i}:=x_i^{r_i-j_i}y_i^{j_i}$ and
    \[ 
        \vec{e}_{\vec{j}}=\vec{e}_{j_1,\ldots,j_f}:=e_{1,j_1}\otimes\cdots\otimes e_{f,j_f} = \bigotimes_{i=1}^f x_i^{r_i-j_i}y_i^{j_i}. 
    \]
    We write $\vec{j}\le\vec{j}'$ if $j_i\le j_i'$ for all $1\le i\le f$, and set $\vec{0}:=(0,\ldots,0)$. Then $\{\vec{e}_{\vec{j}}\}_{\vec{0}\le\vec{j}\le\vec{r}}$ forms an $\mathbb{F}$-basis of $V_{\sigma_{\vec{r}}}$ with $\dim_{\mathbb{F}} V_{\sigma_{\vec{r}}} =\prod_{i=1}^f (r_i+1)$. Define
    \[
        R(\vec{j}):=j_1+j_2p+\cdots+j_fp^{f-1}.
    \]
We denote by $\zeta$ the central character of $\sigma_{\vec{r}}$; explicitly, 
    \begin{equation*}
        \zeta(\varpi_F)=1, \quad \zeta(a)=\bar{a}^{R(\vec{r})} \quad \text{for } a\in\mathcal{O}_F^\times.
    \end{equation*}
    Furthermore, we define $\mathbf{X}$ (resp.\ $\mathbf{Y}$) to be the $\mathbb{F}$-linear projection of $V_{\sigma_{\vec{r}}}$ onto $\Span_{\mathbb{F}}\{\vec{e}_{\vec{0}}\}$ (resp.\ $\Span_{\mathbb{F}}\{\vec{e}_{\vec{r}}\}$) with respect to the basis $\{\vec{e}_{\vec{j}}\}_{\vec{0}\le\vec{j}\le\vec{r}}$.
\end{definition}

Let $\ind^G_{KZ}\sigma_{\vec{r}}$ be the space of locally constant functions $\varphi\colon G\to V_{\sigma_{\vec{r}}}$ with compact support modulo $KZ$, satisfying
\[
    \varphi(kg)=\sigma_{\vec{r}}(k)\varphi(g),\  \forall k\in KZ,\ \forall g \in G.
\] 
The group $G$ acts on $\ind^G_{KZ}\sigma_{\vec{r}}$ by right translation: $(g\varphi)(g')=\varphi(g'g)$. For $g\in G$ and $v\in V_{\sigma_{\vec{r}}}$, let $[g,v] \in \ind^G_{KZ}\sigma_{\vec{r}}$ denote the function supported on $KZg^{-1}$ with $[g,v](g^{-1})=v$. Then we have $g[g',v]=[gg',v]$ and $[gk,v]=[g,\sigma_{\vec{r}}(k)v]$ for all $g,g'\in G$ and $k\in KZ$. 

Since $\ind^G_{KZ}\sigma_{\vec{r}}$ is generated as a $G$-representation by the elements $[1,v]$ for $v\in V_{\sigma_{\vec{r}}}$, any $G$-equivariant endomorphism of $\ind^G_{KZ}\sigma_{\vec{r}}$ is uniquely determined by its action on $[1,v]$.

\begin{proposition}[Barthel--Livné]\label{prop:Hecke operator}
    The endomorphism ring $\End_G(\ind^{G}_{KZ} \sigma_{\vec{r}})$ is isomorphic to $\mathbb{F}[\Phi]$, and the Hecke operator $\Phi$ satisfies the following formula
    \begin{equation}\label{eq:Hecke operator}
        \Phi([1,v])
        =\left[\begin{pmatrix}\varpi_F&0\\0&1\end{pmatrix}^{-1},
              \mathbf Y(v)\right]+\sum_{t\in k_F}
        \left[\begin{pmatrix}1&[t]\\0&\varpi_F\end{pmatrix}^{-1},
              \mathbf X\!\left(\begin{pmatrix}1&[t]\\0&1\end{pmatrix}\cdot v\right)\right],\ \forall v\in V_{\sigma_{\vec{r}}}.
    \end{equation}  
\end{proposition} 

\begin{proof}
    The isomorphism $\End_G(\ind_{KZ}^G \sigma_{\vec{r}}) \cong \mathbb{F}[\Phi]$ is proved in \cite[Proposition~8(1)]{B-L}, where $\Phi$ is denoted by $T$. To verify the explicit formula \eqref{eq:Hecke operator}, we set $\alpha = \begin{psmallmatrix} 1 & 0 \\ 0 & \varpi_F \end{psmallmatrix}$ and $w = \begin{psmallmatrix} 0 & 1 \\ 1 & 0 \end{psmallmatrix}$. By \cite[Proposition~5 and Lemma~7]{B-L} and \cite[\S 2.4 and \S 2.7]{Breuil}, $\Phi$ corresponds via Frobenius reciprocity to the unique function $\varphi_1 \colon G \to \End_{\mathbb{F}}(V_{\sigma_{\vec{r}}})$ supported on the double coset $KZ\alpha^{-1}KZ = KZ\alpha KZ$ satisfying $\varphi_1(k_1 g k_2) = \sigma_{\vec{r}}(k_1)\varphi_1(g)\sigma_{\vec{r}}(k_2)$ for all $k_1, k_2 \in KZ$ and $\varphi_1(\alpha^{-1}) = \mathbf{Y}$. Here the projection $\mathbf{Y}$ is denoted by $U_{\vec{r}}$ in \cite[\S 3.1]{B-L}. 

    Using the single coset decomposition
    \[
        KZ\alpha^{-1}KZ = w\alpha^{-1}KZ \sqcup \bigsqcup_{t \in k_F} \begin{pmatrix} 1 & -[t] \\ 0 & 1 \end{pmatrix} \alpha^{-1} KZ,
    \]
    the general formula \cite[\S 2.3, (9)]{B-L} (see also \cite[\S 5, (19)]{B-L} and \cite[\S 2.5, (4), (7)]{Breuil}) gives
    \begin{equation}\label{eq:the intermediate formula of Phi}
        \Phi([1,v]) = \left[w\alpha^{-1}, \varphi_1(\alpha)\sigma_{\vec{r}}(w)v\right] + \sum_{t \in k_F} \left[\begin{pmatrix} 1 & -[t] \\ 0 & 1 \end{pmatrix}\alpha^{-1}, \varphi_1(\alpha)\sigma_{\vec{r}}\left(\begin{pmatrix} 1 & [t] \\ 0 & 1 \end{pmatrix}\right)v\right],
    \end{equation}
    where $\varphi_1(\alpha) = \sigma_{\vec{r}}(w)\varphi_1(\alpha^{-1})\sigma_{\vec{r}}(w) = \sigma_{\vec{r}}(w)\mathbf{Y}\sigma_{\vec{r}}(w) = \mathbf{X}$. On the right-hand side of \eqref{eq:the intermediate formula of Phi}, since $w\alpha^{-1} = \begin{psmallmatrix} \varpi_F & 0 \\ 0 & 1 \end{psmallmatrix}^{-1} w$ and $w^2=1$, we have
    \[
        \left[w\alpha^{-1}, \varphi_1(\alpha)\sigma_{\vec{r}}(w)v\right] 
        = \left[\begin{pmatrix} \varpi_F & 0 \\ 0 & 1 \end{pmatrix}^{-1} w, \sigma_{\vec{r}}(w)\mathbf{Y}(v)\right]  
        = \left[\begin{pmatrix} \varpi_F & 0 \\ 0 & 1 \end{pmatrix}^{-1}, \mathbf{Y}(v)\right].
    \]
    Moreover, since $\begin{psmallmatrix} 1 & -[t] \\ 0 & 1 \end{psmallmatrix}\alpha^{-1} = \begin{psmallmatrix} 1 & [t] \\ 0 & \varpi_F \end{psmallmatrix}^{-1}$ and $\varphi_1(\alpha)\sigma_{\vec{r}}\!\left(\begin{psmallmatrix} 1 & [t] \\ 0 & 1 \end{psmallmatrix}\right)v = \mathbf{X}\!\left(\begin{psmallmatrix} 1 & [t] \\ 0 & 1 \end{psmallmatrix}\cdot v\right)$ for each $t\in k_F$, we obtain \eqref{eq:Hecke operator}.
\end{proof}

\section{The unramified nonsplit torus}

Recall that $L/F$ is unramified, so $\varpi_F$ is also a uniformizer of $L$. Let $k_L=\mathcal{O}_L/\varpi_F\mathcal{O}_L$ denote its residue field. Choose $\theta\in\mathcal{O}_L^\times$ whose residue generates $k_L$ over $k_F$, so that $\mathcal{O}_L=\mathcal{O}_F[\theta]$. Then there exist $\tau\in\mathcal{O}_F$ and $u\in\mathcal{O}_F^\times$ such that
\begin{equation}\label{eq:unram generator}
    \theta^2=\tau\theta+u,
\end{equation}
where the polynomial $X^2-\bar{\tau} X-\bar{u}$ is irreducible
over $k_F$. We use the embedding
\begin{equation}\label{eq:unram matrix rep}
    \begin{aligned}
        \iota\colon L&\longrightarrow M_2(F),\\
        a+b\theta
        &\longmapsto
        \begin{pmatrix}
            a&b\\
            ub&a+\tau b
        \end{pmatrix}, \quad a,b\in F.
    \end{aligned}
\end{equation}
We identify $L^\times$ with its image in $G$ under $\iota$, so that $\mathcal{O}_L^\times\subset K$ and $L^\times=\mathcal{O}_L^\times Z$.

\subsection{The Mackey decomposition}

In this subsection, we extend the approach of Chen and Wang \cite[Section~3.2.2]{chen-wang} to study the restriction of $\ind_{KZ}^G\sigma_{\vec{r}}$ to the unramified torus $L^\times$. We first determine a set of representatives for the double cosets $KZ\backslash G/L^\times$, and then apply Mackey's formula to decompose $(\ind_{KZ}^G\sigma_{\vec{r}})|_{L^\times}$ into a direct sum of representations compactly induced from open subgroups of $L^\times$. Finally, we compute the explicit action of the Hecke operator $\Phi$ with respect to this decomposition.

\begin{lemma}\label{lem:un double-coset}
    A set of representatives for $KZ\backslash G/L^\times$ is given by
    \begin{equation*}
        \left\{s_k:=\begin{pmatrix} \varpi_F^{k}&0 \\0&1 \end{pmatrix} \ \middle|\ k\in \mathbb{Z}_{\geq 0}\right\}.
    \end{equation*}
\end{lemma}

\begin{proof}
    For $g_1,g_2\in G$, we write $g_1\sim g_2$ if $KZg_1L^\times=KZg_2L^\times$. By the Cartan decomposition $G=\bigsqcup_{k\geq 0}KZs_kK$, every double coset in $KZ\backslash G/L^\times$ has a representative of the form $s_kg$ with $k\geq 0$ and $g\in K$. To show that $s_kg\sim s_k$, it suffices to find $h\in\mathcal{O}_L^\times$ such that $s_kg\iota(h)s_k^{-1}\in K$. Note that for any $g=\begin{psmallmatrix} a&b \\ c&d \end{psmallmatrix}\in K$, we have
    \[
        s_k \begin{pmatrix} a & b \\ c & d \end{pmatrix} s_k^{-1}
        = \begin{pmatrix} a & \varpi_F^k b \\ \varpi_F^{-k} c & d \end{pmatrix},
    \]
    which clearly belongs to $K$ when $c=0$. Therefore, we choose $h\in\mathcal{O}_L^\times$ such that $g\iota(h)$ is upper triangular. 

    Write $g=\begin{psmallmatrix}a&b\\c&d\end{psmallmatrix}$ and set $h:=ud-c\theta\in\mathcal{O}_L$. Since $g\in K$, the elements $c$ and $d$ are not both divisible by $\varpi_F$. Since $u\in\mathcal{O}_F^\times$ and $\bar{\theta}\notin k_F$, we have $\bar{h}=\bar{u}\bar{d}-\bar{c}\bar{\theta}\neq 0$ in $k_L$. Thus $h\in\mathcal{O}_L^\times\subset K$, and
    \[
        g\iota(h) =
        \begin{pmatrix}
            u(ad-bc)&ubd-ac-\tau bc\\
            0&ud^2-c^2-\tau cd
        \end{pmatrix} \in K
    \]
    is upper triangular. It follows that $s_kg\iota(h)s_k^{-1}\in K$, and hence $s_kg\sim s_k$. %Therefore, every double coset has a representative of the form $s_k$.

    For uniqueness, suppose that $KZs_kL^\times=KZs_tL^\times$ with $k,t\geq 0$. Since $L^\times\subset KZ$, we obtain $KZs_kKZ=KZs_tKZ$, which implies $k=t$ by the Cartan decomposition.
\end{proof}

From now on, we write $\sigma$ for $\sigma_{\vec{r}}$ and $V_\sigma$ for $V_{\sigma_{\vec{r}}}$. For $k\in\mathbb{Z}_{\geq 0}$, define 
\begin{equation*}
   L^\times_k:=L^\times\cap s_k^{-1}KZs_k, \ \ \ \sigma_k:=(s_k^{-1})_*\Res^{KZ}_{s_k L^\times s_k^{-1}\cap KZ}\sigma,
\end{equation*}
where $\sigma_k$ is the representation of $L^\times_k$ on $V_\sigma$ given by $\sigma_k(l)=\sigma(s_kls_k^{-1})$ for $l\in L^\times_k$. By Lemma~\ref{lem:un double-coset} and Mackey's formula \cite[Theorem~1.1]{yamamoto}, we have an $L^\times$-equivariant decomposition
\begin{equation}\label{eq:unram Mackey}
    (\ind_{KZ}^G\sigma)|_{L^\times} \simeq \bigoplus_{k\in\mathbb{Z}_{\geq 0}}\ind_{L^\times_k}^{L^\times}\sigma_k,
\end{equation}
where the inclusion $\ind_{L^\times_k}^{L^\times}\sigma_k\hookrightarrow  \ind^G_{KZ}\sigma$ is determined by $[1,v]\mapsto[s_k^{-1},v]$, $v\in V_\sigma$.

The following lemma gives an explicit description of the subgroups $L_k^\times$ and the corresponding representations $\sigma_k$.

\begin{lemma}\label{lem:unram subgroups L_k^times}
    \begin{enumerate}
        \item[($i$)] For $k\geq 0$, we have
        \begin{equation*}
            L^\times_k=
            \begin{cases}
                L^\times,&k=0,\\
                (1+\theta\varpi_F^k\mathcal{O}_F)Z,&k\ge1.
            \end{cases}
        \end{equation*}
        \item[($ii$)] For $k=0$, write $l=\varpi_F^n(a+b\theta)$ with
        $n\in\mathbb{Z}$, $a,b\in\mathcal{O}_F$, and
        $(\bar{a},\bar{b})\ne(0,0)$. Then
        \[
            \sigma_0(l)\vec{e}_{\vec{j}}
            =
            \bigotimes_{i=1}^f
            \left(\bar{a}^{p^{i-1}}x_i+
                  (\bar{u}\bar{b})^{p^{i-1}}y_i\right)^{r_i-j_i}
            \left(\bar{b}^{p^{i-1}}x_i+
                  (\bar{a}+\bar\tau\bar{b})^{p^{i-1}}y_i\right)^{j_i}.
        \]
        \item[($iii$)] For $k\geq 1$, $a\in\mathcal{O}_F^\times$, $b\in\mathcal{O}_F$, and $n\in\mathbb{Z}$, we have
        \[
            \sigma_k\bigl((1+\theta\varpi_F^kb)\varpi_F^na\bigr)
            \vec{e}_{\vec{j}}
            =
            \bar{a}^{R(\vec{r})}
            \bigotimes_{i=1}^f
            \left(x_i+(\bar{u}\bar{b})^{p^{i-1}}y_i\right)^{r_i-j_i}
            y_i^{j_i}.
        \]
    \end{enumerate}
\end{lemma}

\begin{proof}
    Since $L^\times=\mathcal{O}_L^\times Z$, we have $L_k^\times = (\mathcal{O}_L^\times\cap s_k^{-1}KZs_k)Z$. Any $l \in \mathcal{O}_L^\times$ can be written as $l=a+b\theta$ with $a,b\in\mathcal{O}_F$ and $(\bar{a},\bar{b})\ne(0,0)$. Conjugating by $s_k$, we obtain
    \[
        s_k\iota(a+b\theta)s_k^{-1}
        =
        \begin{pmatrix}
            a&\varpi_F^kb\\
            u\varpi_F^{-k}b&a+\tau b
        \end{pmatrix}.
    \]
    Since $\det(s_k\iota(a+b\theta)s_k^{-1})=\det(\iota(a+b\theta))\in \mathcal{O}_F^\times$, the matrix $s_k\iota(a+b\theta)s_k^{-1}$ belongs to $KZ$ if and only if it belongs to $K$. For $k\ge0$, this is equivalent to $b\in\varpi_F^k\mathcal{O}_F$. When $k=0$, this condition holds and $L^\times_0=L^\times$. When $k\geq 1$, the condition implies $\bar{b}=0$ and hence $a \in \mathcal{O}_F^\times$; writing $a+b\theta=a(1+a^{-1}b\theta)$ then yields
    \[
        L^\times_k=(1+\theta\varpi_F^k\mathcal{O}_F)Z,
    \]
    which proves ($i$).

    The formula in ($ii$) follows directly from \eqref{eq:unram matrix rep} and Definition~\ref{Def: Serre weight}. For $k\geq 1$, since
    \[
        s_k\iota\bigl((1+\theta\varpi_F^kb)a\bigr)s_k^{-1}
        = a\begin{pmatrix} 1 & \varpi_F^{2k}b \\ ub & 1+\tau\varpi_F^kb \end{pmatrix}
        \equiv a\begin{pmatrix} 1 & 0 \\ ub & 1 \end{pmatrix} \pmod{\varpi_F},
    \]
    we obtain ($iii$).
\end{proof}

\begin{samepage}
    For $k\in\mathbb{Z}_{\geq 0}$, let $\Phi_k$ denote the restriction of $\Phi$ to the summand $\ind_{L^\times_k}^{L^\times}\sigma_k$ in \eqref{eq:unram Mackey}.
    For $k,l\in\mathbb{Z}_{\geq 0}$, let $\Phi_k^l$ be the composition of $\Phi_k$ with the canonical projection onto the summand $\ind_{L^\times_l}^{L^\times}\sigma_l$. With respect to the Mackey decomposition \eqref{eq:unram Mackey}, the component map $\Phi_k^l$ is described by the following commutative diagram adapted from \cite[p.~5]{liu-wang-yang}:
    \[
        \begin{tikzpicture}[>=stealth,baseline=(current bounding box.center)]
             \node (source) at (0,0)
              {$\displaystyle\ind_{L^\times_k}^{L^\times}\sigma_k$};
             \node (sumsource) at (6.6,0)
              {$\displaystyle\bigoplus_{j\geq 0}\ind_{L^\times_j}^{L^\times}\sigma_j$};
             \node (target) at (0,-1.8)
              {$\displaystyle\ind_{L^\times_l}^{L^\times}\sigma_l$};
             \node (sumtarget) at (6.6,-1.8)
              {$\displaystyle\bigoplus_{j\geq 0}\ind_{L^\times_j}^{L^\times}\sigma_j$};
             \draw[right hook->] (source) -- node[above] {inclusion} (sumsource);
             \draw[->] (sumsource) -- node[right] {$\Phi$} (sumtarget);
             \draw[->>] (sumtarget) -- node[below] {projection} (target);
             \draw[->] (source) -- node[left] {$\Phi_k^l$} (target);
        \end{tikzpicture}
    \]
\end{samepage}

By abuse of notation, for $g\in L^\times$ and $v\in V_\sigma$, we also write $[g,v]$ for the unique function in $\ind_{L^\times_k}^{L^\times}\sigma_k$ supported on $L^\times_kg^{-1}$ with $[g,v](g^{-1})=v$.

The following lemma extends \cite[Lemma~3.24]{chen-wang} and describes the restriction of the Hecke operator $\Phi$ to each summand $\ind_{L_k^\times}^{L^\times}\sigma_k$.

\begin{lemma}\label{lem:unram local Hecke}
    For $k\geq 1$, the morphism $\Phi_k$ admits a decomposition $\Phi_k=(\Phi^+_k,\Phi^-_k)$, where $\Phi_k^+:=\Phi_k^{k+1}$ and $\Phi_k^-:=\Phi_k^{k-1}$. For $k=0$, we have $\Phi_0=\Phi_0^+:=\Phi_0^1$. These maps are given by
    \begin{enumerate}
        \item[($i$)] If $k\geq 1$, then
        \begin{align*}
            \Phi_k^+([1,\vec{e}_{\vec{j}}])
            &=\sum_{t\in k_F}\left[1-\theta\varpi_F^k[t], (\bar{u} t)^{R(\vec{r})-R(\vec{j})} \vec{e}_{\vec{r}}\right],\\
            \Phi_k^-([1,\vec{e}_{\vec{j}}])
            &=[1,\delta_{\vec{0},\vec{j}}\vec{e}_{\vec{0}}].
        \end{align*}

        \item[($ii$)] If $k=0$, then
        \[
            \Phi_0^+([1,\vec{e}_{\vec{j}}])=[1,\delta_{\vec{j},\vec{r}}\vec{e}_{\vec{r}}]+
            \sum_{t\in k_F}\left[\frac{\theta}{1+\theta[t]}, t^{R(\vec{j})}\vec{e}_{\vec{r}}\right].
        \]
    \end{enumerate}
    Here $\delta_{\vec{i},\vec{j}}=1$ if $\vec{i}=\vec{j}$ and $\delta_{\vec{i},\vec{j}}=0$ otherwise.
\end{lemma}

\begin{proof}
    For $t\in k_F$ and $\vec{0}\le\vec{j}\le\vec{r}$, we have
    \[
        \mathbf X\left( \begin{pmatrix}1&[t]\\0&1\end{pmatrix}\cdot \vec{e}_{\vec{j}} \right)=t^{R(\vec{j})}\vec{e}_{\vec{0}},\ \ 
        \mathbf Y(\vec{e}_{\vec{j}}) =\delta_{\vec{j},\vec{r}}\vec{e}_{\vec{r}}.
    \]
    By $G$-equivariance and \eqref{eq:Hecke operator}, we obtain
    \begin{align*}
        \Phi([s_k^{-1},\vec{e}_{\vec{j}}])
        &= \sum_{t\in k_F} \left[ \begin{pmatrix} \varpi_F^{k-1}&\varpi_F^{-1}[t]\\0&1\end{pmatrix}^{-1}, t^{R(\vec{j})}\vec{e}_{\vec{0}} \right] 
        + [s_{k+1}^{-1}, \delta_{\vec{j},\vec{r}}\vec{e}_{\vec{r}}].
    \end{align*}
    If $k\geq 1$, for $t\in k_F^\times$, a direct matrix calculation gives
    \[
        \begin{pmatrix}
            \varpi_F^{k-1}&\varpi_F^{-1}[t]\\0&1
        \end{pmatrix}^{-1}
        =\iota\left( 1-\theta\varpi_F^k[(\bar{u} t)^{-1}] \right)s_{k+1}^{-1}\varpi_F A_{k,t}^{-1},
    \]
    where
    \[
        A_{k,t}=
        \begin{pmatrix}
            \varpi_F^{-1} \left(1-u[t][(\bar{u} t)^{-1}]\right) & [t]-\varpi_F^k(\tau[t]+\varpi_F^k) [(\bar{u} t)^{-1}]\\
            -u[(\bar{u} t)^{-1}] & \varpi_F \left(1-\tau\varpi_F^k[(\bar{u} t)^{-1}]\right)
        \end{pmatrix}.
    \]
    Since $u[t][(\bar{u} t)^{-1}] \equiv1\pmod{\varpi_F}$, every entry of $A_{k,t}$ belongs to $\mathcal{O}_F$. Moreover, $\overline{A}_{k,t} = \begin{psmallmatrix} *&t\\ -t^{-1}&0 \end{psmallmatrix}$ and $\det(\overline{A}_{k,t})=1$. Hence $A_{k,t}\in K$, and
    the first column of $\overline{A_{k,t}^{-1}}$ is $\begin{psmallmatrix} 0 \\ t^{-1} \end{psmallmatrix}$. Consequently,
    \[
        \sigma(A_{k,t}^{-1})\vec{e}_{\vec{0}} = t^{-R(\vec{r})}\vec{e}_{\vec{r}}.
    \]
    It follows that
    \[
        \left[ \begin{pmatrix} \varpi_F^{k-1}&\varpi_F^{-1}[t]\\ 0&1 \end{pmatrix}^{-1},t^{R(\vec{j})}\vec{e}_{\vec{0}} \right]
        =\left[ \iota\left( 1-\theta\varpi_F^k[(\bar{u} t)^{-1}] \right)s_{k+1}^{-1},
        t^{R(\vec{j})-R(\vec{r})}\vec{e}_{\vec{r}} \right].
    \]
    For $t=0$, we have
    \[
        \left[ \begin{pmatrix} \varpi_F^{k-1}&0\\ 0&1 \end{pmatrix}^{-1}, 0^{R(\vec{j})}\vec{e}_{\vec{0}} \right] = [s_{k-1}^{-1}, \delta_{\vec{0},\vec{j}}\vec{e}_{\vec{0}}].
    \]
    Therefore, re-indexing the sum over $t\in k_F^\times$ via $t\mapsto (\bar{u}t)^{-1}$, we obtain
    \begin{align*}
        \Phi([s_k^{-1},\vec{e}_{\vec{j}}])
        &= [s_{k-1}^{-1}, \delta_{\vec{0},\vec{j}}\vec{e}_{\vec{0}}] 
           + \sum_{t\in k_F^\times}
           \left[ \iota(1-\theta\varpi_F^k[t])s_{k+1}^{-1}, (\bar{u} t)^{R(\vec{r})-R(\vec{j})}\vec{e}_{\vec{r}} \right]
           + [s_{k+1}^{-1}, \delta_{\vec{j},\vec{r}}\vec{e}_{\vec{r}}]\\
        &= [s_{k-1}^{-1}, \delta_{\vec{0},\vec{j}}\vec{e}_{\vec{0}}]
           + \sum_{t\in k_F} \left[ \iota(1-\theta\varpi_F^k[t])s_{k+1}^{-1}, (\bar{u} t)^{R(\vec{r})-R(\vec{j})} \vec{e}_{\vec{r}} \right].
    \end{align*}
    This proves $(i)$.
    
    If $k=0$, a direct matrix calculation gives
    \[
        \begin{pmatrix} \varpi_F^{-1}&\varpi_F^{-1}[t]\\ 0&1 \end{pmatrix}^{-1}
        = \iota\left(\frac{\theta}{1+\theta[t]}\right) s_1^{-1}\varpi_F A_{0,t}^{-1},
    \]
    where
    \[
        A_{0,t}=\frac{1}{1+\tau[t]-u[t]^2}\begin{pmatrix}0&1+\tau[t]-u[t]^2\\u&\varpi_F(\tau-u[t])\end{pmatrix}.
    \]
    Since $\bar\theta\notin k_F$, the element $1+\theta[t]\in\mathcal{O}_L^\times$ for every $t\in k_F$. Consequently,
    \[
         N_{L/F}(1+\theta[t])=1+\tau[t]-u[t]^2\in\mathcal{O}_F^\times.
    \]
    The matrix $A_{0,t}$ has integral entries and determinant $-u(1+\tau[t]-u[t]^2)^{-1}\in\mathcal{O}_F^\times$, so it belongs to $K$. Moreover, the first column of $\overline{A_{0,t}^{-1}}$ is $\begin{psmallmatrix}0\\1\end{psmallmatrix}$, so $ \sigma(A_{0,t}^{-1}) ( \vec{e}_{\vec{0}}) = \vec{e}_{\vec{r}}$. Then we have
    \[
        \left[ \begin{pmatrix} \varpi_F^{-1}&\varpi_F^{-1}[t]\\ 0&1 \end{pmatrix}^{-1}, t^{R(\vec{j})}\vec{e}_{\vec{0}} \right]
        = \left[ \iota\left(\frac{\theta}{1+\theta[t]}\right) s_1^{-1}, t^{R(\vec{j})}\vec{e}_{\vec{r}} \right].
    \]
    Therefore, 
    \begin{align*}
        \Phi([1,\vec{e}_{\vec{j}}])
        = [s_1^{-1}, \delta_{\vec{j},\vec{r}}\vec{e}_{\vec{r}}] +
        \sum_{t\in k_F} \left[ \iota\!\left(\frac{\theta}{1+\theta[t]}\right) s_1^{-1}, t^{R(\vec{j})}\vec{e}_{\vec{r}}\right].
    \end{align*}
    Every term belongs to $\ind_{L_1^\times}^{L^\times}\sigma_1$ in \eqref{eq:unram Mackey}. Thus $\Phi_0=\Phi_0^+$. This proves $(ii)$.
\end{proof}

\subsection{Proof of the vanishing theorem}

Our computation of the space of $L^\times$-equivariant functionals is inspired by Barthel and Livné's description of unipotent coinvariants \cite[Lemma~2]{B-L}. From now on, let $\eta\colon L^\times \to \mathbb{F}^\times$ be a smooth character. By the following lemma, it suffices to consider the case $\eta|_Z=\zeta$.

\begin{lemma}\label{lem:unram central character}
    If $\eta|_Z\ne\zeta$, then
    \[
        \Hom_{L^\times}(\ind_{KZ}^G\sigma,\eta)=0.
    \]
\end{lemma}

\begin{proof}
    For every $z\in Z$, $g\in G$, and $v\in V_\sigma$, we have
    \[
        z\cdot[g,v]=[zg,v]=[gz,v]=[g,\sigma(z)v]=\zeta(z)[g,v].
    \]
    Thus $Z$ acts on $\ind_{KZ}^G\sigma$ by the character $\zeta$. Choose $z\in Z$ such that $\eta(z)\ne\zeta(z)$. Then for every $f\in\Hom_{L^\times}(\ind_{KZ}^G\sigma,\eta)$
    and $w\in\ind_{KZ}^G\sigma$, we obtain
    \[
        \zeta(z)f(w)=f(z\cdot w)=z\cdot f(w)=\eta(z)f(w).
    \]
    Since $\zeta(z)\ne\eta(z)$, we have $f(w)=0$. This proves the lemma.
\end{proof}

\begin{definition}
    Suppose that $\eta|_Z=\zeta$. For every $k\ge0$, we define $\ell_k\colon V_\sigma\to\mathbb{F}$ by
    \[
        \begin{cases}
            \ell_k(\vec{e}_{\vec{j}})=\delta_{\vec{0},\vec{j}}, &\text{if } k\ge1,\quad \vec{0}\le\vec{j}\le\vec{r},\\
            \ell_0\in\Hom_{L^\times}(\sigma_0,\eta) \text{ with } \ell_0(\vec{e}_{\vec{0}})=1, &\text{if } k=0,\quad \Hom_{L^\times}(\sigma_0,\eta)\neq 0,\\
            \ell_0=0, &\text{if } k=0,\quad \Hom_{L^\times}(\sigma_0,\eta)=0,
        \end{cases}
    \]
    and also write $\ell_k$ for its extension in $\Hom_{L^\times}(\ind_{L^\times_k}^{L^\times}\sigma_k,\eta)$. These functionals are well-defined by Proposition~\ref{prop:unram local Hom Hecke}($i$) below.
\end{definition}

%By Frobenius reciprocity, we have
%\[
%    \ell_k([h,v])=\eta(h)\ell_k(v), \qquad h\in L^\times,\quad v\in V_\sigma.
%\]

\begin{proposition}\label{prop:unram local Hom Hecke}
    Let $\eta\colon L^\times \to \mathbb{F}^\times$ be a smooth character such that $\eta|_Z=\zeta$.
    \begin{enumerate}
        \item[($i$)] There is an isomorphism
        \[
            \Hom_{L^\times}(\ind_{KZ}^G\sigma,\eta)\simeq\prod_{k\geq 0}\mathbb{F}\ell_k;
        \]
        \item[($ii$)] The map induced by $\Phi$, 
        \begin{align*}
             \Phi^*:\Hom_{L^\times}(\ind_{KZ}^G\sigma,\eta)& \to \Hom_{L^\times}(\ind_{KZ}^G\sigma,\eta) \\
             (a_k\ell_k)_{k\geq 0}&\mapsto(b_k\ell_k)_{k\geq 0},
        \end{align*}
        is given by
        \begin{equation}\label{eq:unram dual Hecke}
            b_k=
            \begin{cases}
                a_{k-1}, &\text{if }k\geq 1, \\
                \delta_{\vec{0},\vec{r}}a_1, &\text{if }k=0, \ \ell_0\ne0,\\
                0, &\text{if }k=0, \ \ell_0=0,
            \end{cases}
        \end{equation}
    where we set $a_0=b_0=0$ when $\ell_0=0$.
    \end{enumerate}
\end{proposition}

\begin{proof}
    $(i)$ By the Mackey decomposition \eqref{eq:unram Mackey} and Frobenius reciprocity, we have
    \begin{equation}\label{eq:unram Hom Mackey Frobenius}
        \Hom_{L^\times}(\ind_{KZ}^G\sigma,\eta)
        \simeq \prod_{k\geq0}\Hom_{L^\times}\left(\ind_{L_k^\times}^{L^\times}\sigma_k,\eta\right)
        \simeq \prod_{k\geq0}\Hom_{L_k^\times}(\sigma_k,\eta|_{L_k^\times}).
    \end{equation}
    Therefore, it suffices to determine $\Hom_{L_k^\times}(\sigma_k,\eta|_{L_k^\times})$ for each $k\geq 0$.

    First, suppose that $k\geq 1$, and let $\overline{N}$ be the lower unipotent subgroup of $\GL_2(k_F)$. Since $\eta$ is smooth and $1+\varpi_F\mathcal{O}_L$ is pro-$p$, we have $\eta(1+\varpi_F\mathcal{O}_L)=1$. Moreover, since $\eta|_Z=\zeta$, every $\mathbb{F}$-linear functional $\xi\colon V_\sigma\to\mathbb{F}$ is $Z$-equivariant. By Lemma~\ref{lem:unram subgroups L_k^times}, $\xi$ is $L_k^\times$-equivariant if and only if
    \[
        \xi\bigl(\sigma_k(1+\theta\varpi_F^k b)v\bigr) = \xi(v), \quad b\in\mathcal{O}_F,\ v\in V_\sigma.
    \]
    It is equivalent to requiring that $\xi$ factor through the $\overline{N}$-coinvariants $\sigma_{\overline{N}}$ of $\sigma$. By \cite[Lemma~2]{B-L}, we have
    \begin{align*}
        \sigma_{\overline{N}}
        &= V_\sigma\Big/\Span_{\mathbb{F}}\{\sigma(n)v-v\mid n\in\overline{N},\ v\in V_\sigma\} \\
        &= V_\sigma\Big/\Span_{\mathbb{F}}\{\vec{e}_{\vec{j}}\mid \vec{0}\leq\vec{j}\leq\vec{r},\ \vec{j}\neq\vec{0}\}.
    \end{align*}
    Consequently, we have
    \[
        \Hom_{L_k^\times}(\sigma_k,\eta|_{L_k^\times}) = \mathbb{F}\ell_k, \quad k\geq 1.
    \]

    Next, suppose that $k=0$. For every $t\in k_F$, we have $1+\theta[t]\in\mathcal{O}_L^\times$ and
    \[
        \sigma_0(1+\theta[t])\vec{e}_{\vec{0}}
        = \sum_{\vec{0}\leq\vec{j}\leq\vec{r}}\left(\prod_{i=1}^f\binom{r_i}{j_i}\right)(\bar{u}t)^{R(\vec{j})}\vec{e}_{\vec{j}},
    \]
    where all the binomial coefficients are nonzero in $\mathbb{F}$, and the exponents $R(\vec{j})$ are distinct integers between $0$ and $q-1$. Since any polynomial over $\mathbb{F}$ of degree less than $q$ that vanishes at every element of $k_F$ is zero, the set $\{\sigma_0(1+\theta[t])\vec{e}_{\vec{0}}\mid t\in k_F\}$ spans $V_\sigma$. For any $\xi\in\Hom_{L^\times}(\sigma_0,\eta)$, we have
    \[
        \xi\bigl(\sigma_0(1+\theta[t])\vec{e}_{\vec{0}}\bigr) = \eta(1+\theta[t])\xi(\vec{e}_{\vec{0}}), \quad t\in k_F.
    \]
    Hence, the functional $\xi$ is uniquely determined by $\xi(\vec{e}_{\vec{0}})$, and $\xi(\vec{e}_{\vec{0}})=0$ implies $\xi=0$. It follows that $\dim_{\mathbb{F}}\Hom_{L^\times}(\sigma_0,\eta)\leq 1$, and any nonzero functional in this space can be uniquely normalized to take the value $1$ at $\vec{e}_{\vec{0}}$. Therefore,
    \[
        \Hom_{L^\times}(\sigma_0,\eta) = \mathbb{F}\ell_0.
    \]
    Substituting the results for $k\geq 1$ and $k=0$ into \eqref{eq:unram Hom Mackey Frobenius} yields $(i)$.

    $(ii)$ Under the isomorphism in $(i)$, via Frobenius reciprocity, each $\ell_k$ is viewed as an element of $\Hom_{L^\times}\bigl(\ind_{L_k^\times}^{L^\times}\sigma_k,\eta\bigr)$ satisfying
    \[
        \ell_k([h,v]) = \eta(h)\ell_k(v), \quad h\in L^\times,\ v\in V_\sigma.
    \]
    Let $\Phi^*\bigl((a_k\ell_k)_{k\geq 0}\bigr) = (b_k\ell_k)_{k\geq 0}$. With the notation $(\Phi_k^\pm)^*\ell_{k\pm 1} = \ell_{k\pm 1}\circ\Phi_k^\pm$, Lemma~\ref{lem:unram local Hecke} implies that restricting $\Phi^*\bigl((a_l\ell_l)_{l\geq 0}\bigr)$ to the $k$-th summand $\ind_{L_k^\times}^{L^\times}\sigma_k$ gives
    \begin{equation}\label{eq:unram Dual Hecke components}
        b_k\ell_k =
        \begin{cases}
            a_1(\Phi_0^+)^*\ell_1, & \text{if } k=0, \\
            a_{k-1}(\Phi_k^-)^*\ell_{k-1} + a_{k+1}(\Phi_k^+)^*\ell_{k+1}, & \text{if } k\geq 1.
        \end{cases}
    \end{equation}
    
    First, we compute $(\Phi_k^-)^*\ell_{k-1}$ for $k\geq 1$. For $k\geq 2$, by Lemma~\ref{lem:unram local Hecke}, we have
    \[
        \bigl((\Phi_k^-)^*\ell_{k-1}\bigr)([1,\vec{e}_{\vec{j}}])
        = \ell_{k-1}\bigl(\Phi_k^-([1,\vec{e}_{\vec{j}}])\bigr)
        = \delta_{\vec{0},\vec{j}}\ell_{k-1}([1,\vec{e}_{\vec{0}}])
        = \delta_{\vec{0},\vec{j}}\delta_{\vec{0},\vec{0}}
        = \ell_k([1,\vec{e}_{\vec{j}}]),
    \]
    so $(\Phi_k^-)^*\ell_{k-1}=\ell_k$. For $k=1$, the same calculation gives $(\Phi_1^-)^*\ell_0=\ell_1$ if $\ell_0\neq 0$, while $(\Phi_1^-)^*\ell_0=0$ if $\ell_0=0$.

    Next, we compute $(\Phi_k^+)^*\ell_{k+1}$. For $k\geq 1$ and $t\in k_F$, since $1-\theta\varpi_F^k[t]\in 1+\varpi_F\mathcal O_L$, we have $\eta(1-\theta\varpi_F^k[t])=1$, and Lemma~\ref{lem:unram local Hecke} gives    
   \begin{equation}\label{eq:Phi_k^+}
        \bigl((\Phi_k^+)^*\ell_{k+1}\bigr)([1,\vec{e}_{\vec{j}}])
        = \ell_{k+1}\bigl(\Phi_k^+([1,\vec{e}_{\vec{j}}])\bigr)
        =\delta_{\vec{0},\vec{r}}\sum_{t\in k_F}(\bar{u} t)^{R(\vec{r})-R(\vec{j})}.
    \end{equation}
    Similarly, for $k=0$, we have
    \begin{equation}\label{eq:Phi_0^+}
        \bigl((\Phi_0^+)^*\ell_{1}\bigr)([1,\vec{e}_{\vec{j}}])
        = \ell_{1}\bigl(\Phi_0^+([1,\vec{e}_{\vec{j}}])\bigr)
        =\left(\delta_{\vec{j},\vec{r}}+\sum_{t\in k_F}t^{R(\vec{j})}\eta\left(\frac{\theta}{1+\theta[t]}\right)\right)\delta_{\vec{0},\vec{r}}.
    \end{equation}
    
    If $\vec{r}\neq\vec{0}$, we have $(\Phi_k^+)^*\ell_{k+1}=0$ for all $k\geq 0$ by \eqref{eq:Phi_k^+} and \eqref{eq:Phi_0^+}. 
    
    If $\vec{r}=\vec{0}$, then $\vec{j}=\vec{0}$. For $k\geq 1$, we have $(\Phi_k^+)^*\ell_{k+1}=0$ by \eqref{eq:Phi_k^+}. For $k=0$, $\sigma_0$ is trivial on $\mathcal{O}_L^\times$, so $\ell_0\neq 0$ if and only if $\eta|_{\mathcal{O}_L^\times}=1$. When $\eta|_{\mathcal{O}_L^\times}=1$, we have $\eta\bigl(\frac{\theta}{1+\theta[t]}\bigr)=1$ for all $t\in k_F$. Then $(\Phi_0^+)^*\ell_1=\ell_0$ by \eqref{eq:Phi_0^+}. When $\eta|_{\mathcal{O}_L^\times}\neq 1$, we have $\Hom_{L^\times}(\sigma_0,\eta)=0$ and hence $(\Phi_0^+)^*\ell_1=0=\ell_0$.

    In summary, $(\Phi_k^+)^*\ell_{k+1}=0$ for $k\geq 1$ and $(\Phi_0^+)^*\ell_1=\delta_{\vec{0},\vec{r}}\ell_0$. Since $a_0=0$ when $\ell_0=0$, substituting these results into \eqref{eq:unram Dual Hecke components} yields \eqref{eq:unram dual Hecke}.%$b_k=a_{k-1}$ for $k\geq 1$ under the convention $a_0=0$ when $\ell_0=0$, $b_0=\delta_{\vec{0},\vec{r}}a_1$ when $\ell_0\neq 0$, and $b_0=0$ when $\ell_0=0$. 
\end{proof}

\begin{theorem}\label{thm:unram main thm}
    Let $\eta\colon L^\times\to\mathbb{F}^\times$ be a smooth character. Then
    \[
        \Hom_{L^\times} \left( \left(\ind_{KZ}^G\sigma/\Phi\right) \big|_{L^\times},\eta \right)=0.
    \]
\end{theorem}

\begin{proof}
    By Lemma~\ref{lem:unram central character}, it suffices to prove the theorem when $\eta|_Z=\zeta$. Applying the functor $\Hom_{L^\times}(-, \eta)$ to the exact sequence
    \begin{equation*}
        0\rightarrow\ind_{KZ}^G\sigma\xrightarrow{\Phi}\ind_{KZ}^G\sigma\rightarrow \ind_{KZ}^G\sigma/\Phi \rightarrow 0,
    \end{equation*}
    we obtain the left-exact sequence
    \[
        0\rightarrow
        \Hom_{L^\times}\bigl((\ind_{KZ}^G\sigma/\Phi)|_{L^\times},\eta\bigr)
        \rightarrow 
        \Hom_{L^\times}\bigl((\ind_{KZ}^G\sigma)|_{L^\times},\eta\bigr)
        \xrightarrow{\Phi^{*}} \Hom_{L^\times}\bigl((\ind_{KZ}^G\sigma)|_{L^\times},\eta\bigr),
    \]
    where
    \[
        \Hom_{L^\times}(\ind_{KZ}^G\sigma,\eta)\simeq \prod_{k\geq 0}\mathbb{F}\ell_k.
    \]
    It suffices to show that the map $\Phi^*$ is injective. By Proposition~\ref{prop:unram local Hom Hecke}, the map $\Phi^{*}$ sends $(a_k\ell_k)_{k\geq 0}$ to $(b_k\ell_k)_{k\geq 0}$, where 
    \[
        b_k=
            \begin{cases}
                a_{k-1}, &\text{if }k\geq 1, \\
                \delta_{\vec{0},\vec{r}}a_1, &\text{if }k=0, \ \ell_0\ne0,\\
                0, &\text{if }k=0, \ \ell_0=0,
            \end{cases}
    \]
    with the convention that $a_0=0$ when $\ell_0=0$. For any $f=(a_k\ell_k)_{k\geq 0} \in \ker(\Phi^{*})$, we have $b_k\ell_k=0$ for every $k\geq 0$. Since $\ell_k\neq 0$ for all $k\geq 1$, it follows that $b_k = a_{k-1} = 0$ for all $k\geq 1$, and hence $a_k=0$ for every $k\geq 0$. Therefore, $f=0$ and the map $\Phi^*$ is injective.
\end{proof}

\section{The split torus}

In this section, we turn to the diagonal split torus of $G$,
\[
    T=\left\{ \begin{pmatrix}a&0\\0&d\end{pmatrix} \mid a,d\in F^\times \right\},
\]
and its open subgroups
\[
    T_0:=T(\mathcal{O}_F)Z = \begin{pmatrix} \mathcal{O}_F^\times&0\\0&1 \end{pmatrix}Z,
    \qquad
    T_k:= \begin{pmatrix} 1+\varpi_F^k\mathcal{O}_F&0\\0&1 \end{pmatrix}Z,
    \quad k\ge1.
\]
We establish the vanishing theorem for $\ind_{KZ}^G\sigma/\Phi$, and hence for supersingular representations, upon restriction to $T$ by working over the subgroup $T_0$. Since $T_0$ is compact modulo $Z$, we can follow the same strategy as for $L^\times$ in the unramified case.

 %\noindent\textcolor{red}{\hdashrule{\linewidth}{1pt}{3pt}}

\subsection{The Mackey decomposition }

In this subsection, we extend the approach of Chen and Wang \cite[Section~4.2.1]{chen-wang} to study the restriction of $\ind_{KZ}^G\sigma$ to $T_0$. We first determine a set of representatives for the double cosets $KZ\backslash G/T_0$, and then apply Mackey's formula to decompose $(\ind_{KZ}^G\sigma)|_{T_0}$ into a direct sum of representations compactly induced from the open subgroups $T_k$ of $T_0$. Finally, we compute the explicit action of the Hecke operator $\Phi$ with respect to this decomposition.

\begin{lemma}\label{lem:T_0 double-coset}
    A set of representatives for the double cosets $KZ\backslash G/T_0$ is given by
    \[
        \left\{
            \begin{pmatrix} \varpi_F^m&0\\0&1 \end{pmatrix},
            \begin{pmatrix} \varpi_F^m&\varpi_F^{-k}\\0&1 \end{pmatrix}\mid 
            m\in\mathbb{Z},\ k\in\mathbb{Z}_{\geq 1}
        \right\}.
    \]
\end{lemma}

\begin{proof}
    Let $B$ be the standard Borel subgroup of upper triangular matrices in $G$. By the Iwasawa decomposition $G=KB$, a set of representatives for $KZ\backslash G\simeq(KZ\cap B)\backslash B$ is given by $\begin{psmallmatrix}\varpi_F^{\mathbb{Z}}&F/\mathcal{O}_F\\0&1\end{psmallmatrix}$. The lemma then easily follows.
\end{proof}

For $m\in\mathbb{Z}$ and $k\in\mathbb{Z}_{\geq 1}$, set $s_{m,0}:= \begin{psmallmatrix}\varpi_F^m&0\\0&1\end{psmallmatrix}$ and $s_{m,k}:= \begin{psmallmatrix}\varpi_F^m&\varpi_F^{-k}\\0&1\end{psmallmatrix}$. For $m\in\mathbb{Z}$ and $k\in\mathbb{Z}_{\geq 0}$, define
\[
    T_{m,k}:=T_0\cap s_{m,k}^{-1}KZs_{m,k}, \qquad
    \sigma_{m,k}:= (s_{m,k}^{-1})_*\Res^{KZ}_{s_{m,k}T_0s_{m,k}^{-1}\cap KZ}\sigma,
\]
where $\sigma_{m,k}$ is the representation of $T_{m,k}$ on $V_\sigma$ given by $\sigma_{m,k}(t)=\sigma(s_{m,k}ts_{m,k}^{-1})$ for $t\in T_{m,k}$. Let $\omega\colon \begin{psmallmatrix}\mathcal{O}_F^\times&0\\0&1\end{psmallmatrix} \rightarrow\mathbb{F}^\times$ be the character sending $\begin{psmallmatrix}a&0\\0&1\end{psmallmatrix}$ to $\bar{a}$. The following lemma gives an explicit description of the subgroups $T_{m,k}$ and the corresponding representations $\sigma_{m,k}$.

\begin{lemma}\label{lem:T_k subgroups}
    \begin{enumerate}
        \item[($i$)] For $m\in\mathbb{Z}$ and $k\ge0$, we have $T_{m,k}=T_k$.
        \item[($ii$)] The $T_{m,0}$-representation $\sigma_{m,0}$ is completely reducible and admits a decomposition
        \[
            \sigma_{m,0}\simeq \bigoplus_{\vec{0}\le\vec{j}\le\vec{r}} \omega^{R(\vec{r})-R(\vec{j})}\boxtimes\zeta.
        \]
        \item[($iii$)] For $k\geq 1$, $a\in\mathcal{O}_F^\times$, $b\in\mathcal{O}_F$, and $n\in\mathbb{Z}$, we have
        \begin{equation*}
            \sigma_{m,k}\left( \begin{pmatrix} 1+\varpi_F^k b&0\\0&1 \end{pmatrix} \varpi_F^n a \right)\vec{e}_{\vec{j}}
            = \zeta(a)\bigotimes_{i=1}^f x_i^{r_i-j_i} \left(-\bar{b}^{p^{i-1}}x_i+y_i\right)^{j_i}.
        \end{equation*}
    \end{enumerate}
\end{lemma}

\begin{proof}
    $(i)$ The case $k=0$ is immediate because $s_{m,0}$ commutes with $T_0$. For $k\geq 1$, since every element of $T_0$ can be written as $\begin{psmallmatrix}c&0\\0&1\end{psmallmatrix}z$ with $c\in\mathcal{O}_F^\times$ and $z\in Z$, conjugating by $s_{m,k}$, we obtain
    \[
        s_{m,k} \begin{pmatrix}c&0\\0&1\end{pmatrix} s_{m,k}^{-1}
        = \begin{pmatrix} c&\varpi_F^{-k}(1-c)\\0&1 \end{pmatrix}.
    \]
    Since its determinant is a unit, this matrix belongs to $KZ$ if and only if it belongs to $K$, which is equivalent to $c\in 1+\varpi_F^k\mathcal{O}_F$. Hence $T_{m,k}=T_k$.

    $(ii)$ For any $\begin{psmallmatrix}c&0\\0&1\end{psmallmatrix}z \in T_{m,0}=T_0$ with $c\in\mathcal{O}_F^\times$ and $z\in Z$, we have
    \[
        \sigma_{m,0}\left( \begin{pmatrix}c&0\\0&1\end{pmatrix}z \right)\vec{e}_{\vec{j}}
        = \bar{c}^{R(\vec{r})-R(\vec{j})} \zeta(z)\vec{e}_{\vec{j}}.
    \]
    Thus each basis vector $\vec{e}_{\vec{j}}$ spans a one-dimensional subrepresentation of $\sigma_{m,0}$ with character $\omega^{R(\vec{r})-R(\vec{j})}\boxtimes\zeta$, which yields the decomposition in $(ii)$.

    $(iii)$ For $k\geq 1$ and $b\in\mathcal O_F$, a direct calculation gives
    \[
        s_{m,k} \begin{pmatrix} 1+\varpi_F^k b&0\\0&1 \end{pmatrix} s_{m,k}^{-1}
        = \begin{pmatrix} 1+\varpi_F^k b&-b\\0&1 \end{pmatrix}
        \equiv \begin{pmatrix} 1&-b\\0&1 \end{pmatrix} \pmod{\varpi_F}.
    \]
    The formula in $(iii)$ follows from Definition~\ref{Def: Serre weight}.
\end{proof}

By Lemma~\ref{lem:T_k subgroups}, the representation $\sigma_{m,k}$ of $T_{m,k}=T_k$ is independent of $m$; we also denote it by $\sigma_k$, so that $\ind_{T_{m,k}}^{T_0}\sigma_{m,k} = \ind_{T_k}^{T_0}\sigma_k$. By Lemma~\ref{lem:T_0 double-coset} and Mackey's formula \cite[Theorem~1.1]{yamamoto}, we have the $T_0$-equivariant decompositions
\begin{equation}\label{eq:T Mackey}
    \left(\ind_{KZ}^G\sigma\right)\big|_{T_0} 
    \simeq \bigoplus_{m\in\mathbb{Z},\,k\ge0} \ind_{T_{m,k}}^{T_0}\sigma_{m,k}
    \simeq \bigoplus_{m\in\mathbb{Z}} \left( \bigoplus_{k\ge0}\ind_{T_k}^{T_0}\sigma_k \right),
\end{equation}
where the inclusion $\ind_{T_{m,k}}^{T_0}\sigma_{m,k} \hookrightarrow \ind_{KZ}^G\sigma$ is determined by $[1,v] \mapsto [s_{m,k}^{-1},v]$ for $v\in V_\sigma$. By abuse of notation, for $g\in T_0$ and $v\in V_\sigma$, we also write $[g,v]$ for the unique function in $\ind_{T_{m,k}}^{T_0}\sigma_{m,k}$ supported on $T_{m,k}g^{-1}$ with $[g,v](g^{-1})=v$.

The following lemma extends \cite[Lemma~4.14]{chen-wang} and describes the restriction of the Hecke operator $\Phi$ to each summand $\ind_{T_{m,k}}^{T_0}\sigma_{m,k}$.

\begin{lemma}\label{lem:T local Hecke}
    For $m\in\mathbb{Z}$ and $k \in \mathbb{Z}_{\geq 0}$, define $\Phi_{m,k}:=\Phi|_{\ind_{T_{m,k}}^{T_0}\sigma_{m,k}}$. Then we can write $\Phi_{m,k}=(\Phi_{m,k}^+,\Phi_{m,k}^-)$, where the morphisms are given by
    \begin{align*}
        \text{for } k\ge 1,\quad \Phi_{m,k}^+\colon \ind_{T_{m,k}}^{T_0}\sigma_{m,k} 
        &\rightarrow \ind_{T_{m-1,k+1}}^{T_0}\sigma_{m-1,k+1}, \\ 
        [1,\vec{e}_{\vec{j}}] &\mapsto \sum_{t\in k_F} \left[\begin{pmatrix} 1+\varpi_F^k[t]&0\\ 0&1 \end{pmatrix}, t^{R(\vec{j})}\vec{e}_{\vec{0}}\right]; \\
        \Phi_{m,0}^+\colon \ind_{T_{m,0}}^{T_0}\sigma_{m,0}
        &\rightarrow \ind_{T_{m-1,1}}^{T_0}\sigma_{m-1,1}, \\ 
        [1,\vec{e}_{\vec{j}}] &\mapsto \sum_{t\in k_F^\times} \left[\begin{pmatrix}[t]&0\\0&1\end{pmatrix}, t^{R(\vec{j})-R(\vec{r})}\vec{e}_{\vec{0}}\right]; \\
        \text{for } k\geq 2,\quad \Phi_{m,k}^-\colon \ind_{T_{m,k}}^{T_0}\sigma_{m,k} 
        &\rightarrow \ind_{T_{m+1,k-1}}^{T_0}\sigma_{m+1,k-1}, \\  
        [1,\vec{e}_{\vec{j}}] &\mapsto [1,\delta_{\vec{j},\vec{r}}\vec{e}_{\vec{r}}]; \\
        \Phi_{m,1}^-\colon \ind_{T_{m,1}}^{T_0}\sigma_{m,1} &\rightarrow\ind_{T_{m+1,0}}^{T_0}\sigma_{m+1,0}, \\ 
        [1,\vec{e}_{\vec{j}}] &\mapsto \left[ 1,\delta_{\vec{j},\vec{r}} \bigotimes_{i=1}^f(-x_i+y_i)^{r_i} \right];
    \end{align*}
    and
    \begin{align*}
        \Phi_{m,0}^- = (\Phi_{m,0}^{-,1},\Phi_{m,0}^{-,2})\colon
        \ind_{T_{m,0}}^{T_0}\sigma_{m,0}&\rightarrow \ind_{T_{m+1,0}}^{T_0}\sigma_{m+1,0}
        \oplus \ind_{T_{m-1,0}}^{T_0}\sigma_{m-1,0}, \\
        [1,\vec{e}_{\vec{j}}] &\mapsto \bigl( [1,\delta_{\vec{j},\vec{r}}\vec{e}_{\vec{r}}], [1,\delta_{\vec{0},\vec{j}}\vec{e}_{\vec{0}}] \bigr).
    \end{align*}
\end{lemma}

\begin{proof}
    The map $\Phi_{m,k}$ is determined by $\Phi([s_{m,k}^{-1},v])$ for $v\in V_\sigma$. By $G$-equivariance and \eqref{eq:Hecke operator}, for $k\ge1$, we have
    \begin{equation*}
        \Phi([s_{m,k}^{-1},\vec{e}_{\vec{j}}])
        =\left[ \begin{pmatrix} \varpi_F^{m+1}&\varpi_F^{-k+1}\\0&1 \end{pmatrix}^{-1}, \delta_{\vec{j},\vec{r}}\vec{e}_{\vec{r}} \right]
        + \sum_{t\in k_F} \left[ \begin{pmatrix} \varpi_F^m&\varpi_F^{-k}+[t]\\0&\varpi_F \end{pmatrix}^{-1}, t^{R(\vec{j})}\vec{e}_{\vec{0}} \right],
    \end{equation*}
    and we define
    \begin{align*}
        \Phi_{m,k}^+([s_{m,k}^{-1},\vec{e}_{\vec{j}}])&:=\sum_{t\in k_F} \left[ \begin{pmatrix} \varpi_F^m&\varpi_F^{-k}+[t]\\0&\varpi_F \end{pmatrix}^{-1}, t^{R(\vec{j})}\vec{e}_{\vec{0}} \right], \\
        \Phi_{m,k}^-([s_{m,k}^{-1},\vec{e}_{\vec{j}}])&:=\left[ \begin{pmatrix} \varpi_F^{m+1}&\varpi_F^{-k+1}\\0&1 \end{pmatrix}^{-1}, \delta_{\vec{j},\vec{r}}\vec{e}_{\vec{r}} \right].
    \end{align*}
    Since
    \[
        \begin{pmatrix} \varpi_F^m&\varpi_F^{-k}+[t]\\ 0&\varpi_F \end{pmatrix}^{-1}
        = \begin{pmatrix} 1+\varpi_F^k[t]&0\\ 0&1 \end{pmatrix}
        s_{m-1,k+1}^{-1}
        \begin{pmatrix} \varpi_F(1+\varpi_F^k[t])&0\\ 0&\varpi_F \end{pmatrix}^{-1},
    \]
    we obtain the formula for $\Phi_{m,k}^+$. The formula for $\Phi_{m,k}^-$ with $k\geq 2$ is clear. For $k=1$, using the identity
    \[
        \begin{pmatrix} \varpi_F^{m+1}&1\\ 0&1 \end{pmatrix}^{-1} 
        = s_{m+1,0}^{-1} \begin{pmatrix}1&-1\\0&1\end{pmatrix},
    \]
    we obtain the formula for $\Phi_{m,1}^-$.

    For $k=0$, we have
    \begin{equation*}
        \Phi([s_{m,0}^{-1},\vec{e}_{\vec{j}}])
        = [s_{m+1,0}^{-1}, \delta_{\vec{j},\vec{r}}\vec{e}_{\vec{r}}]
        + \sum_{t\in k_F} \left[ \begin{pmatrix} \varpi_F^{m-1}&\varpi_F^{-1}[t]\\ 0&1 \end{pmatrix}^{-1}, t^{R(\vec{j})}\vec{e}_{\vec{0}} \right],
    \end{equation*}
    and we define
    \begin{align*}
        \Phi_{m,0}^+([s_{m,0}^{-1},\vec{e}_{\vec{j}}])
        &:= \sum_{t\in k_F^\times} \left[ \begin{pmatrix} \varpi_F^{m-1}&\varpi_F^{-1}[t]\\ 0&1\end{pmatrix}^{-1}, t^{R(\vec{j})}\vec{e}_{\vec{0}} \right],\\
        \Phi_{m,0}^-([s_{m,0}^{-1},\vec{e}_{\vec{j}}])
        &:= \left[ \begin{pmatrix} \varpi_F^{m+1}&0\\ 0&1 \end{pmatrix}^{-1}, \delta_{\vec{j},\vec{r}}\vec{e}_{\vec{r}} \right] + \left[ \begin{pmatrix}\varpi_F^{m-1}&0\\0&1 \end{pmatrix}^{-1}, 0^{R(\vec{j})}\vec{e}_{\vec{0}} \right].
    \end{align*}
    Then the formula for $\Phi_{m,0}^-$ follows. Finally, if $t\neq 0$, we have
    \[
        \begin{pmatrix}\varpi_F^{m-1}&\varpi_F^{-1}[t] \\ 0&1 \end{pmatrix}^{-1}
        = \begin{pmatrix}[t]&0\\0&1\end{pmatrix} 
          s_{m-1,1}^{-1}
          \begin{pmatrix}[t]^{-1}&0\\0&1\end{pmatrix},
    \]
    which gives the formula for $\Phi_{m,0}^+$.
\end{proof}

\subsection{Proof of the vanishing theorem}

Let $\eta\colon T_0\to\mathbb{F}^\times$ be a smooth character. As in Lemma~\ref{lem:unram central character}, we first reduce to the case where $\eta|_Z=\zeta$.

\begin{lemma}\label{lem:T central character}
    If $\eta|_Z\ne\zeta$, then
    \[
        \Hom_{T_0}(\ind_{KZ}^G\sigma,\eta)=0.
    \]
\end{lemma}

\begin{proof}
    Since $Z\subset T_0$ acts on $\ind_{KZ}^G\sigma$ via the central character $\zeta$, the proof is identical to that of Lemma~\ref{lem:unram central character}.
\end{proof}

From now on, assume that $\eta|_Z=\zeta$. Hence we can write
\begin{equation}\label{eq:T eta}
    \eta=\omega^\nu\boxtimes\zeta, \quad \text{for some } \nu\in\{0,\ldots,q-2\}.
\end{equation}

\begin{definition}
    For $k\ge 0$, we define $\mathbb{F}$-linear functionals on $V_\sigma$ by
    \[
        \begin{cases}
            \ell_k(\vec{e}_{\vec{j}})=\delta_{\vec{j},\vec{r}}, & \text{if } k\ge1,\\
            \ell_{0,\vec{a}}(\vec{e}_{\vec{j}})=\delta_{\vec{j},\vec{a}}, & \text{if } k=0,\ \vec{0}\le\vec{a}\le\vec{r},\ R(\vec{r})-R(\vec{a})\equiv\nu\pmod{q-1},
        \end{cases}
    \]
    for $\vec{0}\le\vec{j}\le\vec{r}$. By Proposition~\ref{prop:T local Hom Hecke}($i$) below, these functionals belong to $\Hom_{T_k}(\sigma_k,\eta|_{T_k})$, and we also write $\ell_k$ and $\ell_{0,\vec{a}}$ for their extensions in $\Hom_{T_0}(\ind_{T_k}^{T_0}\sigma_k,\eta)$ via Frobenius reciprocity.
\end{definition}

\begin{proposition}\label{prop:T local Hom Hecke}
    Let $\eta\colon T_0\to\mathbb{F}^\times$ be a smooth character such that $\eta|_Z=\zeta$. Write $\eta=\omega^\nu\boxtimes\zeta$ as in \eqref{eq:T eta}. 
    \begin{enumerate}
        \item[($i$)] We have
        \begin{align*}
            \Hom_{T_k}(\sigma_k,\eta|_{T_k}) &= \mathbb{F}\ell_k, \quad &&\text{if } k \ge 1, \\
            \Hom_{T_0}(\sigma_0,\eta) &= \bigoplus_{\substack{\vec{0}\le\vec{a}\le\vec{r}\\R(\vec{r})-R(\vec{a})\equiv\nu \pmod{q-1}}} \mathbb{F}\ell_{0,\vec{a}}, &&\text{if } k=0,
        \end{align*}
        and hence the isomorphism
        \[
            \Hom_{T_0}\left(\ind_{KZ}^G\sigma,\eta\right)
            \simeq \prod_{m\in\mathbb{Z}} \left( \Hom_{T_0}(\sigma_0,\eta) \times\prod_{k\ge1}\mathbb{F}\ell_k \right);
        \]
        \item[($ii$)] The map induced by $\Phi$,
        \begin{align*}
            \Phi^*\colon\Hom_{T_0}\left(\ind_{KZ}^G\sigma,\eta\right) &\longrightarrow \Hom_{T_0}\left(\ind_{KZ}^G\sigma,\eta\right) \\
            \left(\lambda_m,(a_{m,k}\ell_k)_{k\ge1}\right)_{m\in\mathbb{Z}} &\longmapsto \left(\mu_m,(b_{m,k}\ell_k)_{k\ge1}\right)_{m\in\mathbb{Z}},
        \end{align*}
        is given by
        \begin{equation}\label{eq:T coordinates}
            \begin{cases}
                b_{m,k} = a_{m+1,k-1}, & \text{if } k\ge2,\\
                b_{m,1} = \lambda_{m+1}\left(\bigotimes_{i=1}^f(-x_i+y_i)^{r_i}\right), & \text{if } k=1,\\
                \mu_m(\vec{e}_{\vec{j}}) = \delta_{\vec{j},\vec{r}}\lambda_{m+1}(\vec{e}_{\vec{r}})+\delta_{\vec{0},\vec{j}}\lambda_{m-1}(\vec{e}_{\vec{0}})-\delta_{\vec{r},\vec{0}}\delta_{\nu,0}a_{m-1,1}, & \text{if } k=0,
            \end{cases}
        \end{equation}
        where $\lambda_m, \mu_m\in\Hom_{T_0}(\sigma_0,\eta)$ and $a_{m,k}, b_{m,k}\in\mathbb{F}$.
    \end{enumerate}
\end{proposition}

\begin{proof}
    $(i)$ Applying the functor $\Hom_{T_0}(-,\eta)$ to the Mackey decomposition \eqref{eq:T Mackey} and using Frobenius reciprocity, we have
    \begin{equation}\label{eq:T Hom Mackey Frobenius}
        \Hom_{T_0}\left(\ind_{KZ}^G\sigma,\eta\right)
        \simeq \prod_{m\in\mathbb{Z}} \prod_{k\ge0} \Hom_{T_0}\left(\ind_{T_k}^{T_0}\sigma_k,\eta\right)
        \simeq \prod_{m\in\mathbb{Z}} \prod_{k\ge0} \Hom_{T_k}\left(\sigma_k,\eta|_{T_k}\right).
    \end{equation}
    Therefore, it suffices to determine $\Hom_{T_k}(\sigma_k,\eta|_{T_k})$ for each $k\ge 0$. 

    First, suppose that $k\ge1$, and let $N$ be the upper unipotent subgroup of $\GL_2(k_F)$. Since $\eta|_Z=\zeta$, every $\mathbb{F}$-linear functional $\xi\colon V_\sigma\to\mathbb{F}$ is $Z$-equivariant. Moreover, since $\eta$ is smooth and $1+\varpi_F^k\mathcal{O}_F$ is pro-$p$, we have $\eta\!\left( \begin{psmallmatrix} 1+\varpi_F^k b&0\\ 0&1 \end{psmallmatrix} \right)=1$ for all $b\in\mathcal{O}_F$. By Lemma~\ref{lem:T_k subgroups}$(iii)$, $\xi$ is $T_k$-equivariant if and only if
    \[
        \xi\left(\sigma_k\left(\begin{pmatrix} 1+\varpi_F^k b&0\\ 0&1 \end{pmatrix}\right)v\right) = \xi(v), \quad b\in\mathcal{O}_F,\ v\in V_\sigma.
    \]
    This is equivalent to requiring that $\xi$ factor through the $N$-coinvariants $\sigma_N$ of $\sigma$. By \cite[Lemma~2]{B-L}, we have
    \begin{align*}
        \sigma_N &= V_\sigma\Big/\Span_{\mathbb{F}}\{\sigma(n)v-v\mid n\in N,\ v\in V_\sigma\} \\
        &= V_\sigma\Big/\Span_{\mathbb{F}}\{\vec{e}_{\vec{j}}\mid \vec{0}\le\vec{j}\le\vec{r},\ \vec{j}\ne\vec{r}\}.
    \end{align*}
    Consequently, we have
    \[
        \Hom_{T_k}(\sigma_k,\eta|_{T_k}) = \mathbb{F}\ell_k, \quad k\geq 1.
    \] 

    Next, suppose that $k=0$. Comparing Lemma~\ref{lem:T_k subgroups}$(ii)$ with $\eta=\omega^\nu\boxtimes\zeta$ in \eqref{eq:T eta}, a $T_0$-equivariant functional can be nonzero on $\vec{e}_{\vec{a}}$ if and only if
    \[
        R(\vec{r})-R(\vec{a})\equiv\nu \pmod{q-1}.
    \]
    This directly yields the basis $\{\ell_{0,\vec{a}}\}$ and the explicit description of $\Hom_{T_0}(\sigma_0,\eta)$. Substituting the results for $k\ge 1$ and $k=0$ into \eqref{eq:T Hom Mackey Frobenius} yields $(i)$.

    $(ii)$ Under the isomorphism in $(i)$, via Frobenius reciprocity, each $\ell\in\Hom_{T_k}(\sigma_k,\eta|_{T_k})$ is viewed as an element of $\Hom_{T_0}\bigl(\ind_{T_k}^{T_0}\sigma_k,\eta\bigr)$ satisfying
    \[
        \ell([h,v])=\eta(h)\ell(v), \quad h\in T_0,\ v\in V_\sigma.
    \]
    By Lemma~\ref{lem:T local Hecke}, restricting $\Phi^*\bigl((\lambda_m,(a_{m,k}\ell_k)_{k\ge1})_{m\in\mathbb{Z}}\bigr)$ to the $(m,k)$-th summand $\ind_{T_{m,k}}^{T_0}\sigma_{m,k}$ gives
    \begin{equation}\label{eq:T coordinates-1}
        \begin{cases}
            b_{m,k}\ell_k = a_{m+1,k-1}(\Phi_{m,k}^-)^*\ell_{k-1} + a_{m-1,k+1}(\Phi_{m,k}^+)^*\ell_{k+1}, & \text{if } k\ge2, \\
            b_{m,1}\ell_1 = (\Phi_{m,1}^-)^*\lambda_{m+1} + a_{m-1,2}(\Phi_{m,1}^+)^*\ell_2, & \text{if } k=1, \\
            \mu_m = (\Phi_{m,0}^{-,1})^*\lambda_{m+1} + (\Phi_{m,0}^{-,2})^*\lambda_{m-1} + a_{m-1,1}(\Phi_{m,0}^+)^*\ell_1, & \text{if } k=0.
        \end{cases}
    \end{equation}

    First, we compute $(\Phi_{m,k}^+)^*\ell_{k+1}$. For $k\geq 1$, since $\eta\left( \begin{psmallmatrix} 1+\varpi_F^k[t]&0\\ 0&1 \end{psmallmatrix} \right)=1$, Lemma~\ref{lem:T local Hecke} gives
    \[
        \bigl((\Phi_{m,k}^+)^*\ell_{k+1}\bigr)([1,\vec{e}_{\vec{j}}])
        =\ell_{k+1}(\Phi_{m,k}^+[1,\vec{e}_{\vec{j}}])
        = \delta_{\vec{0},\vec{r}} \sum_{t\in k_F}t^{R(\vec{j})}=0.
    \]
    Thus $(\Phi_{m,k}^+)^*\ell_{k+1}=0$ for $k\ge1$. For $k=0$, since $\eta\left(\begin{psmallmatrix}[t]&0\\0&1\end{psmallmatrix}\right)=t^\nu$ for $t\in k_F^\times$, we have
    \[
        \bigl((\Phi_{m,0}^+)^*\ell_1\bigr) ([1,\vec{e}_{\vec{j}}])
        = \delta_{\vec{0},\vec{r}} \sum_{t\in k_F^\times} t^{\nu+R(\vec{j})-R(\vec{r})}
        = -\delta_{\vec{0},\vec{r}}\delta_{0,\nu}.
    \]
    
    Next, we compute $(\Phi_{m,k}^-)^*\ell_{k-1}$. For $k \geq 2$, Lemma~\ref{lem:T local Hecke} gives
    \[
        \bigl((\Phi_{m,k}^-)^*\ell_{k-1}\bigr)([1,\vec{e}_{\vec{j}}]) 
        =\ell_{k-1}(\Phi_{m,k}^-[1,\vec{e}_{\vec{j}}])
        = \delta_{\vec{j},\vec{r}} = \ell_k([1,\vec{e}_{\vec{j}}]),
    \]
    so $(\Phi_{m,k}^-)^*\ell_{k-1}=\ell_k$. For $k=1$, we have
    \[
        \bigl((\Phi_{m,1}^-)^*\lambda_{m+1}\bigr)([1,\vec{e}_{\vec{j}}])
        = \delta_{\vec{j},\vec{r}} \lambda_{m+1}\left( \bigotimes_{i=1}^f(-x_i+y_i)^{r_i} \right)
        = \lambda_{m+1}\left( \bigotimes_{i=1}^f(-x_i+y_i)^{r_i} \right)\ell_1([1,\vec{e}_{\vec{j}}]).
    \]
    For $k=0$, we have
    \[
        \begin{aligned}
            \bigl((\Phi_{m,0}^{-,1})^*\lambda_{m+1}\bigr) ([1,\vec{e}_{\vec{j}}])
            &= \delta_{\vec{j},\vec{r}} \lambda_{m+1}(\vec{e}_{\vec{r}}),\\
            \bigl((\Phi_{m,0}^{-,2})^*\lambda_{m-1}\bigr) ([1,\vec{e}_{\vec{j}}])
            &= \delta_{\vec{0},\vec{j}} \lambda_{m-1}(\vec{e}_{\vec{0}}).
        \end{aligned}
    \]
    Substituting these identities into \eqref{eq:T coordinates-1} yields \eqref{eq:T coordinates}.
\end{proof}

\begin{theorem}\label{thm:T main thm}
    Let $\eta\colon T_0\to\mathbb{F}^\times$ be a smooth character. Then
    \[
        \Hom_{T_0}\left(\left(\ind_{KZ}^G\sigma/\Phi\right)\big|_{T_0},\eta\right)=0.
    \]
\end{theorem}

\begin{proof}
    By Lemma~\ref{lem:T central character}, it suffices to prove the theorem when $\eta|_Z=\zeta$. Applying the functor $\Hom_{T_0}(-,\eta)$ to the exact sequence
    \begin{equation*}
        0\rightarrow\ind_{KZ}^G\sigma \xrightarrow{\Phi}\ind_{KZ}^G\sigma \rightarrow\ind_{KZ}^G\sigma/\Phi \rightarrow 0,
    \end{equation*}
    we obtain the left-exact sequence
    \begin{equation*}
        0\rightarrow \Hom_{T_0}\left(\left(\ind_{KZ}^G\sigma/\Phi\right)\big|_{T_0},\eta\right) \rightarrow \Hom_{T_0}\left((\ind_{KZ}^G\sigma)|_{T_0},\eta\right) \xrightarrow{\Phi^*} \Hom_{T_0}\left((\ind_{KZ}^G\sigma)|_{T_0},\eta\right),
    \end{equation*}
    where
    \begin{equation*}
        \Hom_{T_0}\left(\ind_{KZ}^G\sigma,\eta\right) \simeq \prod_{m\in\mathbb{Z}} \left( \Hom_{T_0}(\sigma_0,\eta) \times\prod_{k\ge1}\mathbb{F}\ell_k \right).
    \end{equation*}
    It suffices to show that the map $\Phi^*$ is injective. By Proposition~\ref{prop:T local Hom Hecke}, the map $\Phi^*$ sends $\left(\lambda_m,(a_{m,k}\ell_k)_{k\ge1}\right)_{m\in\mathbb{Z}}$ to $\left(\mu_m,(b_{m,k}\ell_k)_{k\ge1}\right)_{m\in\mathbb{Z}}$ via \eqref{eq:T coordinates}. For $\left(\lambda_m,(a_{m,k}\ell_k)_{k\ge1}\right)_{m\in\mathbb{Z}}\in\ker(\Phi^*)$, since $\ell_k\neq 0$ for all $k\geq 1$, we have $\mu_m=0$ and $b_{m,k}=0$ for $m\in\mathbb{Z}$ and $k\geq 1$.  
    
    For $k\ge2$, since $b_{m,k}=0$, we have $a_{m+1,k-1}=0$, and hence
    \[
        a_{m,k}=0, \quad  m\in\mathbb{Z}, \  k\geq 1.
    \]
    
    For $k=1$, since $b_{m,1}=0$, we have
    \begin{equation}\label{eq:fm}
        \lambda_{m+1}\left(\bigotimes_{i=1}^f(-x_i+y_i)^{r_i}\right)=0,\quad  m\in\mathbb{Z}.
    \end{equation}
    If $\vec{r}=\vec{0}$, then \eqref{eq:fm} becomes $\lambda_{m+1}(\vec{e}_{\vec{0}})=0$, which implies $\lambda_m=0$ for all $m\in\mathbb{Z}$.
    
    Assume $\vec{r}\ne\vec{0}$. Since $a_{m,k}=0$, the equations $\mu_{m-1}(\vec{e}_{\vec{r}})=0$ and $\mu_{m+1}(\vec{e}_{\vec{0}})=0$ reduce to
    \[
        \lambda_m(\vec{e}_{\vec{r}})=0 \quad \text{and} \quad \lambda_m(\vec{e}_{\vec{0}})=0, \quad m\in\mathbb{Z}.
    \]
    For the remaining basis vectors $\vec{e}_{\vec{j}}$ with $\vec{0}\leq\vec{j}\leq\vec{r}$ and $\vec{j}\notin\{\vec{0},\vec{r}\}$, the exponents $R(\vec{j})$ are distinct integers in $\{1,\ldots,q-2\}$. By Proposition~\ref{prop:T local Hom Hecke}$(i)$, $T_0$-equivariance requires $\lambda_m$ to be nonzero on at most one such vector. However, since $0\le r_i\leq p-1$, every $\vec{e}_{\vec{j}}$ has a nonzero coefficient in \eqref{eq:fm}. This forces $\lambda_m(\vec{e}_{\vec{j}}) = 0$. Consequently, $\lambda_m=0$ for all $m\in\mathbb{Z}$. Therefore, $\ker(\Phi^*)=0$ and the map $\Phi^*$ is injective.
\end{proof}

\bibliographystyle{alpha} % 设定样式：plain, alpha, abbrv 等
\bibliography{references}  % 这里的名字必须和 .bib 文件名一致（不需要加后缀

\end{document}